\documentclass[a4paper,twoside, 11pt]{amsart}
\usepackage[utf8]{inputenc}
\usepackage[T1]{fontenc}
\usepackage[british]{babel}
\usepackage{amssymb,amsmath,amsthm,amscd,amsfonts,graphics, mathtools}
\usepackage{mathrsfs}
\usepackage{enumerate}
\usepackage{verbatim}
\usepackage{lmodern}
\usepackage[all]{xy}
\usepackage{xcolor}
\usepackage{enumerate}

\usepackage{yhmath}

\usepackage{graphicx}
\usepackage{indentfirst,csquotes}

\usepackage{amssymb,amsthm,amsmath}
\usepackage{xcolor,paralist,hyperref,fancyhdr,etoolbox,graphicx, amsfonts,amssymb,amsmath,kotex,amsthm,mathrsfs,mathtools}
\newtheorem{theorem}{Theorem}[section]
\newtheorem{definition}[theorem]{Definition}
\newtheorem{example}[theorem]{Example}
\newtheorem{lemma}[theorem]{Lemma}
\newtheorem{proposition}[theorem]{Proposition}
\newtheorem{corollary}[theorem]{Corollary}

\newtheorem{remark}[theorem]{Remark}
\newtheorem{thmx}{Theorem}
\newtheorem{corx}{Corollary}

\numberwithin{equation}{section}

\usepackage{lipsum}

\title{Characterizations of Amenable $W^{*}$-Dynamical Systems via Furstenberg Entropy}
\author[Beomrae Jang]{Beomrae Jang}
\address{Department of Mathematical Sciences and the Research Institute of Mathematics, Seoul National University, Gwanak-ro 1, Gwanak-gu, Seoul 08826, Republic of Korea}
\email{bl0108@snu.ac.kr}
\author[Hun Hee Lee]{Hun Hee Lee}
\address{Department of Mathematical Sciences and the Research Institute of Mathematics, Seoul National University, Gwanak-ro 1, Gwanak-gu, Seoul 08826, Republic of Korea}
\email{hunheelee@snu.ac.kr}
\author[Ebrahim Samei]{Ebrahim Samei}
\address{Department of Mathematics and Statistics, University of Saskatchewan, Saskatoon, Saskatchewan, S7N 5E6, Canada}
\email{ebrahim.samei@usask.ca}
\thanks{ES was partially supported by NSERC Discovery Grant RGPIN-2025-04833.}

\begin{document}
\begin{abstract}
We study characterizations of amenable $W^{*}$-dynamical systems via Furstenberg entropy. We first show that, if a countable discrete group has the rapid decay property, then the Furstenberg entropy of the associated crossed product is maximal. Conversely, we prove that maximality of the Furstenberg entropy implies amenability under different assumption. In contrast to the classical setting, however, we also show that the converse fails in general by constructing a genuinely noncommutative counterexample. Finally, we obtain several equivalent characterizations of the maximality of Furstenberg entropy in terms of the Poisson boundary and the noncommutative Radon--Nikodym factor.
\end{abstract}

\maketitle

\section{Introduction}

Recently, Anderson-Sackaney, de Laat, Samei and Wiersma \cite{ADSW24} characterize amenable actions of countable discrete groups with the rapid decay property on stationary spaces in terms of entropy. \cite[Theorem 6.2]{ADSW24} is one of their main results, where they prove that for a countable discrete group $\Gamma$ with the rapid decay property with respect to a length function $\mathcal{L}$ and a nondegenerate probability measure $\mu$ on $\Gamma$ with finite entropy and finite $\log (1+\mathcal{L})$-moment, for any $(\Gamma, \mu)$-stationary standard probability space $(X, \nu)$ whose Koopman representation $\pi_{X}$ is weakly contained in the left regular representation $\lambda_{\Gamma}$ of $\Gamma$, one has $h_{\mu}(X, \nu)=h(\Gamma, \mu)$. Combining this result with earlier work, they further obtain entropy characterizations of amenable actions for such groups (see \cite[Theorem 6.4]{ADSW24}). In particular, their main contribution of this theorem is the implication (ii) $\implies$ (iv), which asserts that under the same conditions on $\Gamma$ and $\mu$, if $(X, \nu)$ is a $(\Gamma, \mu)$-stationary space such that the action $\Gamma \curvearrowright (X, \nu)$ is amenable in the sense of Zimmer, then $h_{\mu}(X, \nu)=h(\Gamma, \mu)$.

An amenable action on a stationary space can be viewed as an amenable $W^*$-dynamical system, as defined by Anantharaman-Delaroche \cite{Ana79}. In addition, Das and Peterson \cite{DP22} study the noncommutative Poisson boundary and entropy (including Shannon entropy, Avez asymptotic entropy, and Furstenberg entropy). This noncommutative framework extends the classical setting, building on earlier work \cite{Izu04}. Consequently, this framework enables us to consider noncommutative analogues of conditions involving entropy or the Poisson boundary that appear in the classical characterizations of amenable actions.

More recently, Zhou \cite{Zho24b, Zho25} further develops the noncommutative framework introduced by Das and Peterson. For example, Zhou \cite[Section 3]{Zho24b} proves several noncommutative analogues of the fundamental theorems of Kaimanovich-Vershik on entropy (\cite{KV83}), thereby providing a deeper understanding of noncommutative entropy. Furthermore, Zhou \cite[Definition 3.4]{Zho24b} introduces the noncommutative Radon--Nikodym factor, which can be viewed as a generalization of the classical Radon--Nikodym factor of a nonsingular $\Gamma$-probability space. Zhou \cite[Theorem 3.2 and Corollary 4.4]{Zho25} also studies the rigidity of noncommutative Furstenberg entropy under ucp maps. More precisely, given a tracial von Neumann algebra $(M, \tau)$, a state-preserving $M$-bimodular ucp map between two stationary $W^*$-extensions of $(M, \tau)$ preserves noncommutative Furstenberg entropy if and only if it induces a $*$-isomorphism between their noncommutative Radon--Nikodym factors. This result enables us to consider the noncommutative counterpart of the equivalence between the maximality of Furstenberg entropy and being a measure-preserving extension of the Poisson boundary in the classical case.

Motivated by the above developments, we formulate several conditions related to the entropy characterizations of amenable $W^*$-dynamical systems (see conditions (i)-(vi) in Section 3). We investigate the relationships among these conditions, in particular the connection between amenability of a $W^*$-dynamical system and the maximality of the Furstenberg entropy of the crossed product. We first consider whether amenability of a $W^*$-dynamical system implies maximality of the Furstenberg entropy of the crossed product. However, this implication fails in general, even in the classical case (see Remark \ref{(i) does not imply (ii) in general}). Nevertheless, it holds if the group has the rapid decay property (\cite[Theorem 6.4]{ADSW24}). We show that the same conclusion remains valid in our noncommutative setting under the same assumption.

As a first step, we generalize \cite[Theorem 6.2]{ADSW24} to the case of tracial states, and the proof follows the same line of argument as in the classical setting. Let $(\mathcal{A}, \Gamma, \alpha)$ be a $W^*$-dynamical system, where $\Gamma$ is a countable discrete group. Let $\mu$ be a nondegenerate probability measure on $\Gamma$ with $H(\Gamma, \mu)<\infty$. Let $\zeta$ be a normal faithful $\mu$-stationary state on $\mathcal{A}$. Let $\varphi$ be a state on $B(\ell^2(\Gamma))$ defined by
\begin{align*}
    \varphi(T)=\sum_{\gamma \in \Gamma} \mu(\gamma) \langle T \delta_{\gamma}, \delta_{\gamma} \rangle,\quad T \in B(\ell^2(\Gamma)).
\end{align*}

\begin{thmx} $\textnormal{(Theorem}$ \ref{key of (i) implies (ii)}\textnormal{)} Suppose that $\Gamma$ has the rapid decay property with respect to a length function $\mathcal{L}$, and that $\mu$ has finite $\log(1+\mathcal{L})$-moment. Assume further that $\zeta$ is tracial and $\pi_{2, \mathcal{A}} \prec \lambda_{\Gamma}$. Then
\begin{align*}
   h_{\varphi}(\mathcal{A} \rtimes \Gamma, \tilde{\zeta})= h(\varphi)= -2 \lim_{n \to \infty} \frac{1}{n} \, \sum_{\gamma \in \Gamma} \, \mu^{*n}(\gamma) \, \log \, \Xi_{\mathcal{A}} (\gamma).
\end{align*}

\end{thmx}

Using this theorem, we generalize \cite[Theorem 6.4, (ii) $\implies$ (iv)]{ADSW24}.

\begin{thmx} \textnormal{(Theorem} \ref{Thm (i) implies (ii)}\textnormal{)} \label{ThmB} Suppose that $\Gamma$ has the rapid decay property with respect to a length function $\mathcal{L}$, and that $\mu$ has finite $\log(1+\mathcal{L})$-moment. Then \textnormal{(i)} $\implies$\textnormal{(ii)}. Equivalently, if $(\mathcal{A}, \Gamma, \alpha)$ is an amenable $W^*$-dynamical system, then \begin{align*}
        h_{\varphi}(\mathcal{A} \rtimes \Gamma, \tilde{\zeta})=h(\varphi).
    \end{align*}
\end{thmx}

Anantharaman-Delaroche \cite[Corollaire 3.7]{Ana82} proves that a $W^*$-dynamical system $(\mathcal{A}, \Gamma, \alpha)$ is amenable if and only if the induced $W^*$-dynamical system on the center, $(Z(\mathcal{A}),\Gamma, \alpha)$, is amenable. Consequently, this reduction allows us to reduce the proof of Theorem \ref{ThmB} to the commutative case.

We now turn to the reverse direction, namely whether maximality of the Furstenberg entropy of the crossed product implies amenability of the $W^*$-dynamical system. Although this holds in the classical case, if a counterexample exists, it must arise in a purely noncommutative setting. Indeed, this implication fails in the noncommutative case, as we will show in Example \ref{(ii) does not imply (i) in general}. This naturally leads to the problem of identifying sufficient conditions under which the implication holds.

To this end, we use \cite[Theorem 3.2 and Corollary 4.4]{Zho25} to show that maximality of the Furstenberg entropy of the crossed product is equivalent to the existence of a state-preserving $*$-isomorphism from the noncommutative Poisson boundary onto the noncommutative Radon--Nikodym factor of the crossed product (Proposition \ref{(ii), (iii), (iv) are equivalent}). This equivalence allows us to establish the reverse implication under suitable conditions. (For the definition of $\mathcal{A}_{\textnormal{RN}}$, see Definition \ref{Gamma-RN-factor def}.)

\begin{thmx}\textnormal{(Theorem} \ref{(ii) implies (i) case}\textnormal{)} Suppose that $Z(\mathcal{A}_{\textnormal{RN}}) \subseteq Z(\mathcal{A})$. (In particular, this condition holds if $\mathcal{A}$ is commutative.)
    Then \textnormal{(ii)} $\implies$ \textnormal{(i)}. Equivalently, if \begin{align*}
        h_{\varphi}(\mathcal{A} \rtimes \Gamma, \tilde{\zeta})=h(\varphi),
    \end{align*} then $(\mathcal{A}, \Gamma, \alpha)$ is an amenable $W^*$-dynamical system.
\end{thmx}

\cite[Proposition 2.6]{AJZ25} shows that, for a tracial state $\zeta$, the inclusion $\mathcal{A}_{\textnormal{RN}} \subseteq Z(A)$ holds, so that the condition of the above theorem is satisfied. Consequently, for a tracial state $\zeta$, the maximality of the Furstenberg entropy of the crossed product implies the amenability of the $W^*$-dynamical system (see Corollary \ref{tracial case (ii) implies (i)}). Combining these results, we obtain characterizations of amenable actions of a discrete group with the rapid decay property on von Neumann algebras equipped with a tracial state. This extends \cite[Theorem 6.4]{ADSW24} to the tracial setting.

\begin{corx}\textnormal{(Corollary} \ref{tracial case RD group, characterization of amenable action}\textnormal{)}
    Suppose that $\Gamma$ has the rapid decay property with respect to a length function $\mathcal{L}$, and that $\mu$ has finite $\log(1+\mathcal{L})$-moment. Assume that $\zeta$ is tracial. Then the following conditions are equivalent.

    \textnormal{(1)} $(\mathcal{A}, \Gamma, \alpha)$ is an amenable $W^*$-dynamical system.

    \textnormal{(2)} $\pi_{2, \mathcal{A}} \prec \lambda_{\Gamma}$.

    \textnormal{(3)} $h_{\varphi}(\mathcal{A} \rtimes \Gamma, \tilde{\zeta})=h(\varphi)$.
\end{corx}
\section{Preliminaries}

\subsection{Relation between hyperstates and ucp maps}
Following \cite{DP22}, let $(M, \tau)$ be a tracial von Neumann algebra, where $\tau$ is a normal faithful tracial state on $M$. Let $\mathcal{A}$ be a von Neumann algebra containing $M$ as a von Neumann subalgebra. We denote by $S_{\tau}(\mathcal{A})$ the set of all hyperstates on $\mathcal{A}$, that is,
\begin{align*}
    S_{\tau}(\mathcal{A})=\{\varphi \in \mathcal{A}^{*} : \varphi \textnormal{ is a state on } \mathcal{A}  \textnormal{ and } \varphi \vert_{M}=\tau \}.
\end{align*}
We say that $\varphi \in S_{\tau}(\mathcal{A})$ is a hypertrace if $\varphi(xT)=\varphi(Tx)$ for every $x \in M$ and $T \in \mathcal{A}$. \cite[Proposition 2.1]{DP22} establishes a correspondence between hyperstates on $\mathcal{A}$ and $M$-bimodular ucp maps from $\mathcal{A}$ into $B(L^2(M, \tau))$. Let $\varphi$ be a hyperstate on $\mathcal{A}$. Via the natural inclusion $L^2(M, \tau) \subseteq L^2(\mathcal{A}, \varphi)$, let $e_{M} \in B(L^2(\mathcal{A}, \varphi))$ be the orthogonal projection of $L^2(\mathcal{A}, \varphi)$ onto $L^2(M, \tau)$. Then one obtains a $M$-bimodular ucp map $\mathcal{P}_{\varphi}:\mathcal{A} \to B(L^2(M, \tau))$ defined by
\begin{align*}
    \mathcal{P}_{\varphi}(T)=e_{M}Te_M, \quad T \in \mathcal{A}.
\end{align*}
The correspondence $\varphi \mapsto \mathcal{P}_{\varphi}$ is a bijection between hyperstates on $\mathcal{A}$ and $M$-bimodular ucp maps from $\mathcal{A}$ into $B(L^2(M, \tau))$. Its inverse is given by
\begin{align*}
    \varphi(T)=\langle \mathcal{P}_{\varphi}(T) \hat{1}, \hat{1} \rangle.
\end{align*}
Furthermore, $\varphi$ is normal if and only if $\mathcal{P}_{\varphi}$ is normal. Moreover, \cite[Lemma 3.1]{Zho24a} shows that $\varphi$ is a hypertrace if and only if $\mathcal{P}_{\varphi}$ is a conditional expectation from $\mathcal{A}$ onto $M$.

Using this correspondence, we define the convolution of hyperstates. For hyperstates $\varphi \in S_{\tau}(B(L^2(M, \tau)))$ and $\psi \in S_{\tau}(\mathcal{A})$, define the convolution $\varphi * \psi \in S_{\tau}(\mathcal{A})$ to be the unique hyperstate on $\mathcal{A}$ satisfying
\begin{align*}
    \mathcal{P}_{\varphi * \psi} = \mathcal{P}_{\varphi} \circ \mathcal{P}_{\psi}.
\end{align*}
In particular, if both $\varphi$ and $\psi$ are normal hyperstates, then so is $\varphi*\psi$. We say that $\psi$ is $\varphi$-stationary if $\varphi * \psi=\psi$.

\subsection{Noncommutative Poisson boundaries and the standard form of normal hyperstates} 
As in the classical setting, the noncommutative Poisson boundary plays a central role in the arguments of our main results. We therefore briefly recall its construction. Let $(M, \tau)$ be a tracial von Neumann algebra. Following \cite[Definition 2.3]{DP22}, we define the noncommutative Poisson boundary of a hyperstate on $B(L^2(M, \tau))$. For the remainder of this paper, we restrict our attention to normal hyperstates. For a normal hyperstate $\varphi \in S_{\tau}(B(L^2(M, \tau)))$ we define the noncommutative Poisson boundary $\mathcal{B}_{\varphi}$ of $M$ with respect to $\varphi$ to be the noncommutative Poisson boundary of the associated normal ucp map $\mathcal{P}_{\varphi}:B(L^2(M, \tau)) \to B(L^2(M, \tau))$ in the sense of Izumi \cite{Izu02}. In other words, $\mathcal{B}_{\varphi}$ is a von Neumann algebra that is isomorphic to the space of harmonic operators
\begin{align*}
    \textnormal{Har}(B(L^2(M, \tau)), \mathcal{P}_{\varphi}) =\{T \in B(L^2(M, \tau)) : \mathcal{P}_{\varphi}(T)=T \}
\end{align*}
as an operator system. We denote by $\mathcal{P}: \mathcal{B}_{\varphi} \to \textnormal{Har}(B(L^2(M, \tau)), \mathcal{P}_{\varphi})$ the normal unital completely isometric surjection and call it the $\varphi$-Poisson transform. Since $\mathcal{P}_{\varphi}$ is $M$-bimodular, we can view $\mathcal{B}_{\varphi}$ as containing $M$ as a subalgebra and $\mathcal{P} \vert_{M} = \textnormal{id}_{M}$. By \cite[Proposition 2.4]{DP22}, $\mathcal{B}_{\varphi}$ is an injective von Neumann algebra.

If $\varphi \in S_{\tau}(B(L^2(M, \tau)))$ is a hyperstate, we say that $\varphi$ is regular if the restriction of $\mathcal{P}_{\varphi}$ to $M'$ preserves the canonical trace on $M'$. We also say that $\varphi$ is generating if $M$ is the largest $*$-subalgebra of $B(L^2(M, \tau))$ contained in $\textnormal{Har}(B(L^2(M, \tau)), \mathcal{P}_{\varphi})$.

Following \cite[Proposition 2.8]{DP22}, every normal hyperstate $\varphi \in S_{\tau}(B(L^2(M, \tau)))$ admits a $\tau$-orthogonal sequence $\{z_n\} \subseteq M$, obtained from the spectral decomposition of the associated density matrix, such that $\underset{n}{\sum} \, z_{n}^{*}z_{n}=1$ and
\begin{align*}
    \varphi(T)=\sum_{n} \, \langle T \hat{z_n^{*}}, \hat{z_{n}^{*}} \rangle, \quad T \in B(L^2(M, \tau)).
\end{align*}
We call this representation the standard form of $\varphi$. Using the standard form, we obtain equivalent characterizations of regular and generating normal hyperstates. By \cite[Proposition 2.5]{DP22}, $\varphi$ is regular if and only if $\underset{n}{\sum} \, z_{n}z_{n}^{*}=1$, and $\varphi$ is generating if and only if the unital $*$-algebra generated by $\{z_{n}\}$ is weakly dense in $M$. We say that $\varphi$ is strongly generating if the unital algebra generated by $\{z_{n} \}$ is weakly dense in $M$. By \cite[Proposition 2.7]{DP22}, if $M$ is a factor, then for any normal regular strongly generating hyperstate $\varphi \in S_{\tau}(B(L^2(M, \tau)))$, $\mathcal{B}_{\varphi}$ is also a factor.

We consider the canonical state on the noncommutative Poisson boundary. Following \cite[Proposition 2.9]{DP22}, for a normal strongly generating hyperstate $\varphi \in S_{\tau}(B(L^2(M, \tau)))$, we define the stationary state $\zeta_{\varphi} :=\varphi \circ \mathcal{P} \in S_{\tau}(\mathcal{B}_{\varphi})$ on $\mathcal{B}_{\varphi}$. Then $\zeta_{\varphi}$ is a normal faithful $\varphi$-stationary hyperstate.

\subsection{Entropy} 
We next recall the entropy notions that enter the characterizations of amenable $W^{*}$-dynamical systems in Section \ref{main section} . Let $(M, \tau)$ be a tracial von Neumann algebra. Following \cite[Section 5]{DP22}, we define several notions of entropy. Let $\varphi \in S_{\tau}(B(L^2(M, \tau)))$ be a normal hyperstate. Let $A_{\varphi} \in B(L^2(M, \tau))$ be the corresponding density matrix, that is,
\begin{align*}
    \varphi(T)= \operatorname{Tr} \left( A_{\varphi} T \right), \quad T \in B(L^2(M, \tau)).
\end{align*}
We define the entropy of $\varphi$ to be the von Neumann entropy of $A_{\varphi}$ :
\begin{align*}
    H(\varphi)= -\operatorname{Tr}\left(A_{\varphi} \log A_{\varphi} \right).
\end{align*}
If we further assume that $\varphi$ is regular and $H(\varphi)<\infty$, then the asymptotic entropy of $\varphi$ is defined by
\begin{align*}
    h(\varphi)=\lim_{n \to \infty} \frac{H(\varphi^{*n})}{n}.
\end{align*}
For the remainder of this subsection, we assume that $\varphi \in S_{\tau}(B(L^2(M, \tau)))$ is a normal regular strongly generating hyperstate such that $H(\varphi)<\infty$.  Let $\mathcal{A}$ be a von Neumann algebra containing $M$, and let $\zeta \in S_{\tau}(\mathcal{A})$ be a normal faithful $\varphi$-stationary hyperstate. Let $\Delta:L^2(\mathcal{A}, \zeta) \to L^2(\mathcal{A}, \zeta)$ be the modular operator associated with $\zeta$, and let
\begin{align*}
    \Delta=\int_{0}^{\infty} \lambda \, dE(\lambda)
\end{align*}
be its spectral decomposition. Let $e$ be the orthogonal projection of $L^2(\mathcal{A}, \zeta)$ onto $L^2(M, \tau)$. The Furstenberg entropy of $(\mathcal{A}, \zeta)$ with respect to $\varphi$ is defined by
\begin{align*}
    h_{\varphi}(\mathcal{A}, \zeta):= -\int \log \, \lambda \, d \varphi(e E(\lambda) e)= -\varphi\left(e \left( \log \Delta \right) e \right).
\end{align*}

\cite[Section 5]{DP22} and \cite[Section 3]{Zho24b} established several fundamental properties of this entropy. In particular,
\begin{align*}
    h_{\varphi}(\mathcal{A}, \zeta) \leq h(\varphi),
\end{align*}
and
\begin{align*}
    h_{\varphi}(\mathcal{B}_{\varphi}, \zeta_{\varphi})=h(\varphi).
\end{align*}
Moreover, $\mathcal{B}_{\varphi}$ is trivial, i.e., $\mathcal{B}_{\varphi}=M$ if and only if $h(\varphi)=0$. 

\subsection{Noncommutative Radon--Nikodym factors} 
The notion of the Radon--Nikodym factor of a $W^{*}$-dynamical system introduced later in this paper is closely related to Zhou's noncommutative Radon--Nikodym factor. We therefore begin by recalling the latter. Let $(M, \tau)$ be a tracial von Neumann algebra, let $\mathcal{A}$ be a von Neumann algebra containing $M$, and let $\zeta \in S_{\tau}(\mathcal{A})$  be a normal faithful hyperstate on $\mathcal{A}$. Following \cite[Definition 3.4]{Zho24b}, the noncommutative Radon--Nikodym factor of $(\mathcal{A}, \zeta)$ is defined by
\begin{align*}
    (\mathcal{A}, \zeta)_{\textnormal{RN}} :=(\mathcal{A}_{\textnormal{RN}}, \zeta \vert _{\mathcal{A}_{\textnormal{RN}}}),
\end{align*}
where $\mathcal{A}_{\textnormal{RN}}$ is the von Neumann subalgebra of $\mathcal{A}$ generated by
\begin{align*}
    \{\sigma_{t}^{\zeta}(x) : x \in M, t \in \mathbb{R} \},
\end{align*}
and $\{\sigma_{t}^{\zeta} \}_{t \in \mathbb{R}}$ is the modular automorphism group of $(\mathcal{A}, \zeta)$. Following \cite[Definition 4.1]{Zho25}, we say that $(\mathcal{A}, \zeta)$ is RN-irreducible if $\mathcal{A}_{\textnormal{RN}}=\mathcal{A}$. \cite[Example 4.2]{Zho25} observes that for any normal regular strongly generating hyperstate $\varphi \in S_{\tau}(B(L^2(M, \tau)))$ with $H(\varphi)< \infty$, the $\varphi$-Poisson boundary $\mathcal{B}_{\varphi}$ is RN-irreducible.

\cite[Example 3.5]{Zho24b} shows that the noncommutative Radon--Nikodym factor is a generalization of the classical one. We briefly recall this example. Let $\Gamma$ be a countable discrete group, and let $(X, \nu)$ be a nonsingular $\Gamma$-probability measure space, that is, two measures $\gamma \nu$ and $\nu$ are mutually absolutely continuous for every $\gamma \in \Gamma$. Let $(M, \tau)$ be the tracial von Neumann algebra given by $M=L(\Gamma)$, the group von Neumann algebra of $\Gamma$ and $\tau$ is the canonical trace on $L(\Gamma)$. We consider the hyperstate $\zeta \in S_{\tau}(L^{\infty}(X, \nu) \rtimes \Gamma)$ given by
\begin{align*}
    \zeta\biggl( \, \sum_{\gamma \in \Gamma} a_{\gamma}\lambda_{\gamma} \biggr) = \int_{X} a_{e} \, d \nu.
\end{align*}
Then the noncommutative Radon--Nikodym factor is given by
\begin{align*}
\left(L^{\infty}(X, \nu) \rtimes \Gamma \right)_{\textnormal{RN}}=L^{\infty}( (X, \nu)_{\textnormal{RN}}) \rtimes \Gamma.
\end{align*}
Here, the Radon--Nikodym factor of $(X, \nu)$ is the nonsingular $\Gamma$-space $(X_{\textnormal{RN}}, \Sigma_{\textnormal{RN}}, \nu_{\textnormal{RN}})$, where $\Sigma_{\textnormal{RN}}$ is generated by
\begin{align*}
    \biggl\{ \frac{d( \gamma\nu)}{d\nu} \ : \gamma \in \Gamma\biggr\},
\end{align*}
$X_{\textnormal{RN}}$ is the topological model of $\Sigma_{\textnormal{RN}}$, and $\nu_{\textnormal{RN}}=\nu \vert _{\Sigma_{\textnormal{RN}}}$.

Using the noncommutative Radon--Nikodym factor, Zhou \cite{Zho25} establishes a rigidity theorem for the Furstenberg entropy under state preserving $M$-bimodular ucp maps. Let $(M, \tau)$ be a tracial von Neumann algebra, and let $\varphi \in S_{\tau}(B(L^2(M, \tau)))$ be a normal regular strongly generating hyperstate with $H(\varphi)<\infty$. Let $\mathcal{A}_1$ and $\mathcal{A}_2$ be von Neumann algebras containing $M$, respectively. Let $\zeta_1$ and $\zeta_2$ be normal faithful $\varphi$-stationary hyperstates on $\mathcal{A}_1$ and $\mathcal{A}_2$, respectively. Suppose that there exists a state preserving $M$-bimodular ucp map
\begin{align*}
    \mathcal{P}:(\mathcal{A}_1, \zeta_1) \to (\mathcal{A}_2, \zeta_2).
\end{align*}
Then, by \cite[Theorem 3.2]{Zho25},
\begin{align*}
    h_{\varphi}(\mathcal{A}_1, \zeta_1) \leq h_{\varphi}(\mathcal{A}_2, \zeta_2).
\end{align*}
Moreover, equality holds if and only if the restriction
\begin{align*}
    \mathcal{P}|_{(\mathcal{A}_1)_{\textnormal{RN}}}:(\mathcal{A}_{1})_{\textnormal{RN}} \to (\mathcal{A}_{2})_{\textnormal{RN}}
\end{align*}
is a $*$-isomorhpism between the Radon--Nikodym factors of $(\mathcal{A}_1, \zeta_1)$ and $(\mathcal{A}_2, \zeta_2)$. Furthermore, \cite[Corollary 4.4]{Zho25} shows that $ h_{\varphi}(\mathcal{A}_1, \zeta_1) = h_{\varphi}(\mathcal{B}_{\varphi}, \zeta_{\varphi})$ if and only if there exists a state preserving $M$-bimodular $*$-isomorphism $(\mathcal{A}_1, \zeta_1)_{\textnormal{RN}} \cong (\mathcal{B}_{\varphi}, \zeta_{\varphi})$.

\subsection{Connection between Das and Peterson's Noncommutative Setting and the Classical Theory} 
In this subsection, we explain the connection between Das and Peterson's noncommutative setting and the classical theory. This connection enables us to view the entropy characterizations of amenable $W^*$-dynamical systems developed in Section \ref{main section} as a natural generalization of the entropy characterizations of amenable actions of groups on stationary spaces.

Let $\Gamma$ be a countable discrete group. Let $\mu$ be a probability measure on $\Gamma$, and let $\lambda:\Gamma \to B(\ell^2(\Gamma))$ be the left regular representation. Set $M=L(\Gamma)$, the group von Neumann algebra of $\Gamma$, and let $\tau$ be the canonical trace on $M$ defined by
\begin{align*}
    \tau(x)=\langle x \delta_{e}, \delta_{e} \rangle , \quad x \in M,   
\end{align*}
which is a normal faithful tracial state on $M$. Throughout this subsection, we regard $(M,\tau)$ as our underlying tracial von Neumann algebra, and we canonically identify $L^2(M,\tau)$ with $\ell^2(\Gamma)$. Let $\varphi \in S_{\tau}(B(L^2(M, \tau)))$ be the hyperstate defined by
\begin{align*}
    \varphi(T)= \sum_{\gamma \in \Gamma} \, \mu(\gamma) \langle T \delta{_\gamma}, \delta_{\gamma} \, \rangle, \quad T \in B(\ell^{2}(\Gamma)).
\end{align*}
Then $\varphi$ is a normal hyperstate on $B(L^2(M, \tau))$. Its standard form is given by
\begin{align*}
    \varphi(T)= \sum_{\gamma \in \Gamma} \, \mu(\gamma) \langle T \delta_{\gamma}, \delta_{\gamma} \rangle = \sum_{\gamma \in \Gamma} \, \left\langle T \widehat{\left( \mu(\gamma)^{\frac{1}{2}}\lambda_{\gamma^{-1}}^{*} \right)}, \widehat{\left( \mu(\gamma)^{\frac{1}{2}}\lambda_{\gamma^{-1}}^{*} \right)} \right\rangle.
\end{align*}
Indeed, enumerate
\begin{align*}
    \{z_{n}\}_{n}=\{\mu(\gamma)^{\frac{1}{2}}\lambda_{\gamma^{-1}} : \gamma \in \operatorname{supp} \mu \}.
\end{align*}
Then $\{ z_{n} \}$ is a $\tau$-orthogonal family and
\begin{align*}
    \sum_{n} \, z_{n}^{*}z_{n}=\sum_{\gamma} \, \mu(\gamma) 1=1.
\end{align*}
Hence this is the standard form of $\varphi$. Moreover, $\varphi$ is automatically regular since
\begin{align*}
    \sum_{n} \, z_{n}z_{n}^{*}=\sum_{\gamma} \, \mu(\gamma) 1=1.
\end{align*}
Furthermore, $\varphi$ is strongly generating if and only if $\mu$ is nondegenerate, that is, $\operatorname{supp}\mu$ generates $\Gamma$ as a semigroup.

The entropy of $\varphi$ coincides with the Shannon entropy of $\mu$. Using the standard form of $\varphi$, we obtain
\begin{align*}
    H(\varphi)= -\textnormal{Tr} \left(A_{\varphi} \, \textnormal{log} A_{\varphi} \right)= -\sum_{n} \, \lVert z_n \rVert _{2}^{2} \, \log ( \lVert z_{n} \rVert _{2}^{2} ) = -\sum_{\gamma} \, \mu(\gamma) \, \log \mu(\gamma) =H(\Gamma, \mu).
\end{align*}
We next show that the asymptotic entropy of $\varphi$ coincides with the Avez asymptotic entropy of $\mu$. To this end, we first verify that the convolution of two hyperstates defined above corresponds to the convolution of two probability measures on $\Gamma$. For a probability measure $\mu$ on $\Gamma$, temporarily denote $\varphi_{\mu} \in S_{\tau}(B(L^2(M, \tau)))$ be the hyperstate defined by
\begin{align*}
    \varphi_{\mu}(T)= \sum_{\gamma \in \Gamma} \, \mu(\gamma) \langle T \delta{_\gamma}, \delta_{\gamma} \rangle, \quad T \in B(L^2(M, \tau)).
\end{align*}
Then, for any probability measures $\mu_{1}$ and $\mu_{2}$ on $\Gamma$, the convolution $\mu_{1} * \mu_{2}$ corresponds to the convolution $\varphi_{\mu_{1}} * \varphi_{\mu_{2}}$ of the associated hyperstates, that is,
\begin{align*}
    \varphi_{\mu_{1}*\mu_{2}}=\varphi_{\mu_{1}}*\varphi_{\mu_{2}}.
\end{align*}
Consequently, in our setting, if $H(\varphi)=H(\Gamma, \mu)<\infty$, then
\begin{align*}
    h(\varphi)= \lim_{n \to \infty} \frac{H(\varphi^{*n})}{n}= \lim_{n \to \infty} \frac{H(\Gamma, \mu^{*n})}{n}=h(\Gamma, \mu).
    \end{align*}
    
    Throughout the remainder of this subsection, we assume that $\mu$ is nondegenerate, so that $\varphi$ is strongly generating. Using \cite[Theorem 4.1]{Izu04}, we describe the relation between the $\varphi$-Poisson boundary and the classical $\mu$-Poisson boundary of $\Gamma$. If $(B, \nu_{B})$ denotes the $\mu$-Poisson boundary of $\Gamma$, then
    \begin{align*}
        L^{\infty}(B, \nu_{B}) \rtimes \Gamma \cong \operatorname{Har}\bigl( B(L^2(M, \tau), \mathcal{P}_{\varphi} \bigr) \cong \mathcal{B}_{\varphi}.
    \end{align*}
    
    Finally, we explain how Das and Peterson's noncommutative Furstenberg entropy recovers the classical Furstenberg entropy, following \cite[Example 5.3]{DP22}. Let $\Gamma$ $\curvearrowright (X, \nu)$ be a nonsingular action on a probability space, that is, the measures $\gamma \nu$ and $\nu$ are mutually absolutely continuous for every $\gamma \in \Gamma$. Let
    \begin{align*}
        \mathcal{A}=L^{\infty}(X, \nu) \rtimes \Gamma,
    \end{align*}
    which we regard as a von Neumann algebra containing $M=L(\Gamma)$ via the canonical identification $M \cong 1 \otimes M$. Let $\zeta \in S_{\tau}(\mathcal{A})$ be the hyperstate on $\mathcal{A}$ defined by
    \begin{align*}
        \zeta\biggl(\, \sum_{\gamma \in \Gamma} a_{\gamma} \lambda_{\gamma} \biggr) = \int_{X} a_{e} \, d \nu.
    \end{align*}
    By \cite[Corollary 3.7]{Haa78}, $\zeta$ is the dual weight of $\int_{X} \cdot \, d \nu$. Moreover, $\zeta$ is a normal faithful hyperstate, and
    \begin{align*}
    (\varphi * \zeta) \biggl(\, \sum_{\gamma \in \Gamma} a_{\gamma} \lambda_{\gamma} \biggr) = \int_{X} a_{e} \, d(\mu * \nu).
\end{align*}
In particular, $\zeta$ is $\varphi$-stationary if and only if $\nu$ is $\mu$-stationary, and we henceforth assume that this condition is satisfied. It then follows from \cite[Example 5.3]{DP22} that
\begin{align*}
    h_{\varphi}(\mathcal{A}, \zeta)=h_{\mu}(X, \nu).
\end{align*}

\subsection{Amenable $W^*$-dynamical systems} 
Let $(\mathcal{A}, \Gamma, \alpha)$ be a $W^*$-dynamical system where $\mathcal{A}$ is a von Neumann algebra, $\Gamma$ is a countable discrete group, and $\alpha:\Gamma \to \operatorname{Aut}(\mathcal{A})$ is a group homomorphism. Following \cite{Ana79}, we say that $(\mathcal{A}, \Gamma, \alpha)$ is an amenable $W^*$-dynamical system if there exists a $\Gamma$-equivariant norm-one projection
\begin{align*}
    P:\ell^{\infty}(\Gamma) \bar{\otimes} \mathcal{A} \to \mathcal{A} \cong 1 \otimes \mathcal{A}.
\end{align*}
Here, $\ell^{\infty}(\Gamma)$ is equipped with the left translation action.  \cite[Corollaire 3.7]{Ana82} shows that a $W^*$-dynamical system $(\mathcal{A}, \Gamma, \alpha)$ is amenable if and only if the induced $W^*$-dynamical system $(Z(\mathcal{A}),\Gamma, \alpha)$ is amenable. Furthermore, \cite[Corollaire 3.8]{Ana82} shows that if $(\mathcal{A}_1, \Gamma, \alpha)$ is a $W^*$-dynamical subsystem of $(\mathcal{A}, \Gamma, \alpha)$, $(\mathcal{A}_{1}, \Gamma, \alpha)$ is amenable, and $Z(\mathcal{A}_{1}) \subseteq Z(\mathcal{A})$, then $(\mathcal{A}, \Gamma, \alpha)$ is also an amenable $W^*$-dynamical system. Indeed, Anantharaman established these two results under the assumption that $\Gamma$ is a countable discrete group and $\mathcal{A}$ has a separable predual. Nevertheless, by virtue of \cite[Théorème 3.3]{Ana87}, these results can be extended without such restrictions.

\subsection{Groups with rapid decay property} 
We recall the definition of a countable discrete group with the rapid decay property. Let $\Gamma$ be a countable discrete group. Let $\mathcal{L}$ be a length function on $\Gamma$, that is, $\mathcal{L}$ is a function
\begin{align*}
    \mathcal{L}:\Gamma \to [0, \infty),
\end{align*}
satisfying
\begin{align*}
    \mathcal{L}(e)=0, \quad \mathcal{L}(s^{-1})=\mathcal{L}(s), \quad \textnormal{and} \quad \mathcal{L}(st) \leq \mathcal{L}(s)+\mathcal{L}(t),
\end{align*}
for every $s, t \in \Gamma$. Here, $e$ denotes the identity element of $\Gamma$. We consider the weighted $\ell^2$-norm depending on a parameter $s \geq 0$ defined by
\begin{align*}
    \lVert f \rVert _{\mathcal{L}, s}= \sqrt{\sum_{\gamma \in \Gamma} \, |f(\gamma)|^{2}\left(1+\mathcal{L}(\gamma)\right)^{2s}}, \quad f \in \mathbb{C}[\Gamma].
\end{align*}
We say that $\Gamma$ has the rapid decay property with respect to a length function $\mathcal{L}$ if there exist constants $c \geq 1$ and $s \geq 0$ such that
\begin{align*}
    \lVert f \rVert _{C_{r}^{*}(\Gamma)} \leq c \lVert f \rVert _{\mathcal{L}, s},
\end{align*}
for every $f \in \mathbb{C}[\Gamma]$. Here, $C_{r}^{*}(\Gamma)$ is the reduced group $C^{*}$-algebra of $\Gamma$. For equivalent characterizations of the rapid decay property, as well as examples and nonexamples, we refer the reader to \cite{Cha17}.
\section{Characterizations of amenable $W^*$-dynamical systems by entropy}\label{main section}

In this section, we study the characterizations of amenable $W^*$-dynamical systems via Furstenberg entropy. Let $(\mathcal{A}, \Gamma, \alpha)$ be a $W^*$-dynamical system, where $\mathcal{A}$ is a von Neumann algebra, $\Gamma$ is a countable discrete group, and $\alpha:\Gamma \to \operatorname{Aut}(\mathcal{A})$ is a group homomorphism. Let $\mu$ be a nondegenerate probability measure on  $\Gamma$  with $H(\Gamma, \mu)<\infty$, and let $\zeta$ be a normal faithful state on $\mathcal{A}$.  Let $\mathcal{H}=L^2(\mathcal{A},\zeta)$, and regard $\mathcal{A}$ as a von Neumann subalgebra of $B(\mathcal{H})$. Let $M=L(\Gamma)$ be the group von Neumann algebra of $\Gamma$, and let $\tau$ be its canonical trace, given by
\begin{align*}
    \tau(x)=\langle x\delta_e, \delta_e \rangle, \quad x \in M.
\end{align*}
Let $\pi:\mathcal{A} \to B(\mathcal{H}\otimes \ell^2(\Gamma)) $ be the normal faithful representation defined by
\begin{align*}
\pi(a)(\xi \otimes \delta_g)=\alpha_{g^{-1}}(a)(\xi) \otimes \delta_g,
\end{align*}
for every $a \in \mathcal{A}, \, g \in \Gamma$, and $\xi \in \mathcal{H}$. Let $\tilde{\zeta}$ be the dual weight of $\zeta$, that is, the normal faithful state on the crossed product $\mathcal{A} \rtimes \Gamma$, the von Neumann subalgebra of $B(\mathcal{H}\otimes \ell^2(\Gamma))$ generated by $\pi(\mathcal{A})$ and $1 \otimes L(\Gamma)$, given by
\begin{align*}
\tilde{\zeta}\biggl(\, \sum_{\gamma \in \Gamma} \pi(a_{\gamma})(1 \otimes \lambda_{\gamma})\biggr)=\zeta(a_{e}),
\end{align*}
for $a_{\gamma} \in \mathcal{A} $ (see \cite[Corollary 3.7]{Haa78}). Then $\tilde{\zeta}$ is a normal faithful hyperstate. Let $\varphi \in S_{\tau}(B(\ell^2(\Gamma)))$ be the hyperstate on $B(\ell^2(\Gamma))$ defined by
\begin{align*}
\varphi(T)=\sum_{\gamma \in \Gamma} \,\mu(\gamma) \langle T\delta_{\gamma}, \delta_{\gamma}\rangle,
\end{align*}
for every $T \in B(\ell^2(\Gamma))$. Then $\varphi$ is a normal regular strongly generating hyperstate on $B(\ell^2(\Gamma))$. Moreover, for $a_{\gamma} \in \mathcal{A}$,
\begin{align*}
    (\varphi * \tilde{\zeta}) \biggl(\, \sum_{\gamma \in \Gamma} \pi(a_{\gamma})(1 \otimes \lambda_{\gamma}) \biggr)=\sum_{\gamma \in \Gamma} \, \mu(\gamma)\zeta(\alpha_{\gamma^{-1}}(a_e))=\mu * \zeta(a_e).
\end{align*}
In particular, $\tilde{\zeta}$ is $\varphi$-stationary if and only if $\zeta$ is $\mu$-stationary. Throughout the remainder of this section, we assume that $\zeta$ is $\mu$-stationary, or equivalently, that $\tilde{\zeta}$ is $\varphi$-stationary.

Throughout this section, we identify $(M,\tau)$ with $(1\otimes M,1\otimes\tau)$ and suppress this identification from the notation. Thus, we regard $M$ as a von Neumann subalgebra of $\mathcal A\rtimes\Gamma$. Since $\tilde{\zeta} \in S_{\tau}(\mathcal{A} \rtimes \Gamma)$ is a normal faithful $\varphi$-stationary hyperstate, where $\varphi$ is a normal regular strongly generating hyperstate on $B(\ell^2(\Gamma))$, the Furstenberg entropy $h_{\varphi}(\mathcal{A} \rtimes \Gamma, \tilde{\zeta})$ is well-defined and satisfies
\begin{align*}
    h_{\varphi}(\mathcal{A} \rtimes \Gamma, \tilde{\zeta})\leq h(\varphi)=h(\Gamma, \mu).
\end{align*}
Let $\mathcal{B}_{\varphi}$ be the $\varphi$-Poisson boundary, and let $\zeta_{\varphi}$ be its stationary state. Let $(\mathcal{A} \rtimes \Gamma, \tilde{\zeta})_{\text{RN}}=((\mathcal{A} \rtimes \Gamma)_{\text{RN}}, \tilde{\zeta} \vert_{(\mathcal{A} \rtimes \Gamma)_{\text{RN}}})$ be the noncommutative Radon--Nikodym factor of $(\mathcal{A} \rtimes \Gamma, \tilde{\zeta})$, where $(\mathcal{A} \rtimes \Gamma)_{\text{RN}}$ is the von Neumann subalgeba of $\mathcal{A} \rtimes \Gamma$ generated by $\{ \sigma_{t}^{\tilde{\zeta}}(x) : x \in M, t \in \mathbb{R} \}$, and $\{ \sigma_{t}^{\tilde{\zeta}} \}_{t \in \mathbb{R}}$ is the modular automorphism group of $(\mathcal{A} \rtimes \Gamma, \tilde{\zeta})$. Throughout the remainder of this section, we fix the notation introudced above. We can now consider the following four conditions.

\smallskip
(i) $(\mathcal{A}, \Gamma, \alpha)$ is an amenable $W^{*}$-dynamical system.

(ii) $h_{\varphi}(\mathcal{A} \rtimes \Gamma, \tilde{\zeta})=h(\varphi)$.

(iii) There exists a state-preserving $M$-bimodular ucp map
\begin{align*}
    \mathcal{P}:(\mathcal{B}_{\varphi}, \zeta_{\varphi}) \to (\mathcal{A} \rtimes \Gamma, \tilde{\zeta}).
\end{align*} 

(iv) There exists a state-preserving $M$-bimodular $*$-isomorphism
\begin{align*}
    \mathcal{P}:(\mathcal{B}_{\varphi}, \zeta_{\varphi}) \to (\mathcal{A} \rtimes \Gamma, \tilde{\zeta})_{\textnormal{RN}}.
\end{align*} 

\smallskip
We now investigate the relationships among the four conditions. As a first step, we establish the equivalence of conditions (ii), (iii), and (iv), which follows immediately from Zhou's theorem.

\begin{proposition} \label{(ii), (iii), (iv) are equivalent}
The following conditions are equivalent.

\textnormal{(ii)} $h_{\varphi}(\mathcal{A} \rtimes \Gamma, \tilde{\zeta})=h(\varphi)$.

\textnormal{(iii)} There exists a state-preserving $M$-bimodular ucp map
\begin{align*}
    \mathcal{P}:(\mathcal{B}_{\varphi}, \zeta_{\varphi}) \to (\mathcal{A} \rtimes \Gamma, \tilde{\zeta}).
\end{align*}

\textnormal{(iv)} There exists a state-preserving $M$-bimodular $*$-isomorphism
\begin{align*}
    \mathcal{P}:(\mathcal{B}_{\varphi}, \zeta_{\varphi}) \to (\mathcal{A} \rtimes \Gamma, \tilde{\zeta})_{\textnormal{RN}}.
\end{align*}
\end{proposition}

\begin{proof}
\text{(ii)} $\implies$ \text{(iv)}: This follows immediately from \cite[Corollary 4.4]{Zho25}.

\text{(iv)} $\implies$ \text{(iii)}: This is immediate.

\text{(iii)} $\implies$ \text{(ii)}: By \cite[Theorem 3.2]{Zho25}, we have
\begin{align*}
    h(\varphi) = h_{\varphi}(\mathcal{B}_{\varphi}, \zeta_{\varphi}) \leq h_{\varphi}( \mathcal{A} \rtimes {\Gamma}, \tilde{\zeta}) \leq h(\varphi).
\end{align*}
Hence $h_{\varphi}(\mathcal{A} \rtimes \Gamma, \tilde{\zeta})=h(\varphi)$.
\end{proof}

We now investigate the relationship between conditions (i) and (ii). In particular, we ask whether they are equivalent and, if not, under what additional assumptions either implication holds. Before addressing these questions, we first show that the present setting and the corresponding problem generalize their classical counterparts.

\begin{remark} Let $(X, \nu)$ be a $(\Gamma, \mu)$-stationary standard probability space. Let $\mathcal{A}=L^{\infty}(X, \nu)$, and $\zeta=\int_{X} \cdot d\nu$ be the canonical state on $\mathcal{A}$. Then, by \cite[Example 5.3]{DP22},
\begin{align*}
        h_{\varphi}(\mathcal{A} \rtimes {\Gamma}, \tilde{\zeta})=h_{\mu}(X, \nu).
    \end{align*}
    Moreover, by \cite[Proposition 4.1]{Zim77}, the action $\Gamma \curvearrowright (X, \nu)$ is amenable if and only if the induced $W^*$-dynamical system $(L^{\infty}(X, \nu), \Gamma)$ is amenable. Therefore, our framework recovers the classical setting as a special case. \end{remark}

We also record several equivalent characterizations of the condition that the action is state-preserving.

\begin{proposition} \label{state preserving action equivalent condition}
    The following conditions are equivalent.

    \textnormal{(1)} $\alpha:\Gamma \to \textnormal{Aut}(\mathcal{A})$ is $\zeta$-preserving, equivalently, $\zeta\left(\alpha_{\gamma}(a) \right)=\zeta(a)$, for every $a \in \mathcal{A}$ and $\gamma \in \Gamma$.

    \textnormal{(2)} $\tilde{\zeta}$ is a hypertrace.

    \textnormal{(3)} $h_{\varphi}(\mathcal{A} \rtimes \Gamma, \tilde{\zeta})=0$
    
\end{proposition}

\begin{proof}
    \textnormal{(1)} $\iff$ \textnormal{(2)} For every $g \in \Gamma$, we have
    \begin{align*}
        \tilde{\zeta} \Bigl( \bigl(\, \sum_{\gamma \in \Gamma} \, \pi(a_{\gamma}) \left(1 \otimes \lambda_{\gamma} \right) \bigr) \left(1 \otimes \lambda_{g} \right) \Bigr)=\zeta(a_{g^{-1}}),
    \end{align*}
    and
    \begin{align*}
    \tilde{\zeta} \Bigl( \left(1 \otimes \lambda_{g} \right) \bigl(\, \sum_{\gamma \in \Gamma} \, \pi(a_{\gamma}) \left(1 \otimes \lambda_{\gamma} \right) \bigr) \Bigr)&=\tilde{\zeta} \Bigl(\, \sum_{\gamma \in \Gamma} \, \pi\left(\alpha_{g}(a_{\gamma})\right) \left(1 \otimes \lambda_{g} \right) \left(1 \otimes \lambda_{\gamma} \right) \Bigr)\\&=\zeta\bigl( \alpha_{g}(a_{g^{-1}}) \bigr).
\end{align*}
Hence, $\tilde{\zeta}$ is a hypertrace if and only if the action $\alpha$ is $\zeta$-preserving.

\textnormal{(2)} $\iff$ \textnormal{(3)} This is an immediate consequence of \cite[Lemma 5.14]{DP22}.
\end{proof}

The preceding proposition shows that not every $W^{*}$-dynamical system admits a normal faithful $\mu$-stationary state. The following proposition illustrates this phenomenon for $\ell^{\infty}(\Gamma)$, where $\Gamma$ is an infinite discrete group.

\begin{proposition}
    Let $\Gamma$ be an infinite countable discrete group. Then $\ell^{\infty}(\Gamma)$ admits no normal faithful $\mu$-stationary state for any nondegenerate probability measure $\mu$ on $\Gamma$.
\end{proposition}

\begin{proof}
    Suppose that there exists a normal faithful $\mu$-stationary state $\zeta$ on $\ell^{
    \infty}(\Gamma)$ for some nondegenerate probability measure $\mu$ on $\Gamma$. Then $\tilde{\zeta}$ is a normal faithful $\varphi$-stationary hyperstate on $\ell^{\infty}(\Gamma) \rtimes \Gamma$. Since $\ell^{\infty}(\Gamma) \rtimes \Gamma \cong B(\ell^2(\Gamma))$ and $\tilde{\zeta}$ is $\varphi$-stationary, \cite[Example 5.5]{DP22} yields
    \begin{align*}
        h_{\varphi}(\ell^{\infty}(\Gamma) \rtimes \Gamma, \tilde{\zeta})=-\operatorname{Tr}\bigl(A_{\varphi * \tilde{\zeta}} \, \log A_{\tilde{\zeta}}\bigr)+\operatorname{Tr}\bigl(A_{\tilde{\zeta}} \, \log A_{\tilde{\zeta}}\bigr)=0.
    \end{align*}
    Here, $A_{\varphi * \tilde{\zeta}}$ and $A_{\tilde{\zeta}}$ denote the density matrices associated with $\varphi*\tilde{\zeta}$ and $\tilde{\zeta}$, respectively. By Proposition \ref{state preserving action equivalent condition}, the left translation action on $\ell^{\infty}(\Gamma)$ is $\zeta$-preserving. Equivalently, $\zeta$ is a normal invariant mean on $\ell^{\infty}(\Gamma)$. Hence, $\Gamma$ must be finite, a contradiction.
\end{proof}

\begin{remark}
     In the preceding proposition, the assumption that $\mu$ is nondegenerate may be replaced by the weaker assumption that $\operatorname{supp}\mu$ generates $\Gamma$ as a group. Indeed, the same argument applies without change.
\end{remark}

We will first consider whether (i) implies (ii). However, this implication fails even in the classical case.

\begin{remark} \label{(i) does not imply (ii) in general}
    Consider a $W^*$-dynamical system $(\mathcal{A}, \Gamma, \alpha)$, where $\mathcal{A}=\mathbb{C}$ and $\Gamma$ is a countable amenable group but not Choquet--Deny (for example, $\mathbb{Z} \times S_{\infty}$, where $S_{\infty}$ denotes the group of finite permutations of $\mathbb{N}$). Then since $\Gamma$ is amenable, $(\mathcal{A}, \Gamma, \alpha)$ is an amenable $W^*$-dynamical system. Since $\Gamma$ is non-Choquet--Deny, there exists a nondegenerate probability measure $\mu$ on $\Gamma$ with $H(\Gamma, \mu)<\infty$ whose $\mu$-Poisson boundary is nontrivial. Let $\zeta=\textnormal{id}_{\mathbb{C}}$. Then $\mathbb{C} \rtimes \Gamma=M$. Consequently,
    \begin{align*}
        h_{\varphi}(\mathbb{C} \rtimes \Gamma, \tilde{\zeta})=0<h(\varphi)=h(\Gamma, \mu).
    \end{align*}
    Therefore, condition (i) holds, whereas condition (ii) does not.
\end{remark}

This naturally leads to the question of identifying additional assumptions under which (i) implies (ii). In the classical case, \cite[Theorem 6.4]{ADSW24} proves that this implication holds whenever the group has the rapid decay property with respect to a length function $\mathcal{L}$ and $\mu$ has finite $\log (1+\mathcal{L})$-moment. We show that the same conclusion remains valid in our noncommutative setting under the same assumption. Moreover, our proof readily reduces to the commutative case.

\begin{theorem} \label{Thm (i) implies (ii)}
    Suppose that $\Gamma$ has the rapid decay property with respect to a length function $\mathcal{L}$, and that $\mu$ has finite $\log(1+\mathcal{L})$-moment. Then \textnormal{(i)} $\implies$\textnormal{(ii)}. Equivalently, if $(\mathcal{A}, \Gamma, \alpha)$ is an amenable $W^*$-dynamical system, then
    \begin{align*}
        h_{\varphi}(\mathcal{A} \rtimes \Gamma, \tilde{\zeta})=h(\varphi).
    \end{align*}\end{theorem}

Before proving this theorem, we recall two facts. First, by \cite[Corollaire 3.7]{Ana82} (see also \cite[Théorème 3.3]{Ana87}), a $W^*$-dynamical system $(\mathcal{A}, \Gamma, \alpha)$ is amenable if and only if the induced $W^*$-dynamical system $(Z(\mathcal{A}),\Gamma, \alpha)$ is amenable. Second, by the proof of \cite[Theorem 3.6]{Zho24b}, we have that \begin{align*}
    h_{\varphi}(Z(\mathcal{A}) \rtimes \Gamma, \widetilde{\zeta \vert _{Z(\mathcal{A)}}}) \leq h_{\varphi}(\mathcal{A} \rtimes \Gamma, \tilde{\zeta}).
\end{align*} Therefore, we may reduce the proof of the theorem to the commutative case. Since the proofs in the commutative case and the tracial state case are similar, we consider the tracial state case to gain a better understanding of the argument.

For the moment, we assume that $\zeta
$ is tracial, so that we may work with the associated noncommutative $L_{p}$-spaces. Note that for each $\gamma \in \Gamma$, there is a unique Radon--Nikodym derivative
\begin{align*}
    \frac{d(\gamma \zeta)}{d\zeta} \in L^{1}(\mathcal{A}, \zeta)_{+}
\end{align*}
such that
\begin{align*}
    \gamma\zeta(a)=\zeta(\alpha_{\gamma^{-1}}(a))=\zeta\biggl(\frac{d(\gamma \zeta)}{d\zeta}a \biggr),
\end{align*}
for every $a \in \mathcal{A}$. We now introduce the noncommutative analogue of the Koopman representation. Let $x \in L^{2}(\mathcal{A}, \zeta)$, and let $\{a_n\} \subseteq \mathcal{A}$ be any sequence converging to $x$ in $L^2(\mathcal{A},\zeta)$. It is straightforward to verify that, for every $\gamma \in \Gamma$, the sequence
\begin{align*}
    \Bigl\{ \left(\frac{d(\gamma\zeta)}{d\zeta} \right)^{\frac{1}{2}}\alpha_{\gamma}(a_n) \Bigr\}
\end{align*}
is Cauchy in $L^2(\mathcal{A}, \zeta)$. Define the noncommutative $L^2$-Koopman representation of $\Gamma$ on $L^2(\mathcal{A}, \zeta)$ by
\begin{align*}
    \pi_{2, \mathcal{A}}:\Gamma \to B(L^2(\mathcal{A}, \zeta)),
\end{align*}
where
\begin{align*}
    \pi_{2, \mathcal{A}}(\gamma)(x)=\lim_{n \to \infty} \biggl(\frac{d(\gamma\zeta)}{d\zeta} \biggr)^{\frac{1}{2}}\alpha_{\gamma}(a_n),
\end{align*}
with $\gamma, x$ and $\{a_n\}$ as above. It is straightforward to verify that $\pi_{2, \mathcal{A}}$ is well-defined and defines a unitary representation of $\Gamma$. In particular, if $\alpha:\Gamma \to \textnormal{Aut}(\mathcal{A})$ is $\zeta$-preserving, then this noncommutative $L^{2}$-Koopman representation coincides with the usual induced action of $\Gamma$ on $\mathcal{H}=L^{2}(\mathcal{A}, \zeta)$. We also define the map
\begin{align*}
    \Xi_{\mathcal{A}}:\Gamma \to (0, \infty)
\end{align*}
by
\begin{align*}
    \Xi_{\mathcal{A}}(\gamma)=\langle \pi_{2, \mathcal{A}}(\gamma)1_{\zeta}, 1_{\zeta} \rangle=\zeta\left( \biggl(\frac{d(\gamma \zeta)}{d\zeta}\biggr)^{\frac{1}{2}} \right),
\end{align*}
for every $\gamma \in \Gamma$. Let $\iota:\mathcal{A} \to B(L^2(\mathcal{A}, \zeta))$ be the canonical inclusion given by left multiplication. It is straightforward to check that $(\iota, \pi_{2, \mathcal{A}})$ is a normal covariant representation of $(\mathcal{A}, \Gamma, \alpha)$. We first derive a formula for the Furstenberg entropy of the crossed product in the tracial state case.

\begin{proposition} \label{formula of furstenberg type entropy}
    Suppose that $\zeta$ is tracial. Then
    \begin{align*}
        h_{\varphi}(\mathcal{A} \rtimes \Gamma, \tilde{\zeta})=-\sum_{\gamma \in \Gamma} \,\mu(\gamma)\zeta\left(\log\biggl( \frac{d(\gamma^{-1}\zeta)}{d\zeta} \biggr) \right).
    \end{align*}
\end{proposition}

\begin{proof}
    Note that
    \begin{align*}
        (D(\zeta \circ \alpha_{\gamma}) : D\zeta)_{t}=(D(\gamma^{-1}\zeta) : D\zeta)_{t}=\biggl( \frac{d(\gamma^{-1}\zeta)}{d\zeta} \biggr)^{it},
    \end{align*}
    for every $\gamma \in \Gamma$ and $t \in \mathbb{R}$. Therefore, by \cite[Lemma 5.4]{DP22} and \cite[Theorem 1.17(ii)]{Tak03},
    \begin{align*}
     h_{\varphi}(\mathcal{A} \rtimes \Gamma, \tilde{\zeta})&=i \, \lim_{t \to 0} \frac{1}{t}\left[ \left(\sum_{\gamma \in \Gamma} \, \mu(\gamma)\tilde{\zeta}\left( \left(1 \otimes \lambda_{\gamma^{-1}} \right) \sigma^{\tilde{\zeta}}_{t}\left(1 \otimes \lambda_{\gamma} \right) \right) \right)-1  \right]
     \\ &=i \, \lim_{t \to 0} \frac{1}{t} \left[\left( \sum_{\gamma \in \Gamma} \, \mu(\gamma) \tilde{\zeta}\left(\left(1 \otimes \lambda_{\gamma^{-1}} \right) \left(1 \otimes \lambda_{\gamma} \right) \, \pi \left(\left( D \left( \zeta \circ \alpha_{\gamma} \right) : D\zeta \right)_{t} \right) \right) \right) -1 \right]
     \\ &=i \, \lim_{t \to 0} \frac{1}{t} \left[ \left(\sum_{\gamma \in \Gamma} \, \mu(\gamma)\zeta\left(\left( D\left(\zeta \circ \alpha_{\gamma} \right) : D\zeta)_{t} \right) \right) \right)-1 \right]
     \\&= -\lim_{t \to 0} \frac{\underset{{\gamma \in \Gamma}}{\sum} \, \mu(\gamma)\left(\zeta \left( \left(\frac{d(\gamma^{-1}\zeta)}{d\zeta} \right) ^{it} \right) -1 \right)}{it}
     \\&= -\sum_{\gamma \in \Gamma} \, \mu(\gamma) \zeta \left( \log \left( \frac{d\left(\gamma^{-1}\zeta\right)}{d\zeta} \right) \right).
         \end{align*}
\end{proof}

We now prove the following noncommutative analogue of \cite[Theorem 6.2]{ADSW24}. We write $\pi_{2, \mathcal{A}} \prec \lambda_{\Gamma}$ to indicate that the Koopman representation $\pi_{2, \mathcal{A}}$ of $\Gamma$ on $L^2(\mathcal{A}, \zeta)$ is weakly contained in the left regular representation $\lambda_{\Gamma}$ of $\Gamma$.

\begin{theorem} \label{key of (i) implies (ii)}
Suppose that $\Gamma$ has the rapid decay property with respect to a length function $\mathcal{L}$, and that $\mu$ has finite $\log(1+\mathcal{L})$-moment. Assume further that $\zeta$ is tracial and $\pi_{2, \mathcal{A}} \prec \lambda_{\Gamma}$. Then
\begin{align*}
   h_{\varphi}(\mathcal{A} \rtimes \Gamma, \tilde{\zeta})= h(\varphi)= -2 \lim_{n \to \infty} \frac{1}{n} \, \sum_{\gamma \in \Gamma} \, \mu^{*n}(\gamma) \, \log \, \Xi_{\mathcal{A}} (\gamma).
\end{align*}
\end{theorem}
    \begin{proof}
        The proof follows the same argument as that of \cite[Theorem 6.2]{ADSW24}, using Proposition \ref{formula of furstenberg type entropy}.    \end{proof}

We are now in a position to prove Theorem \ref{Thm (i) implies (ii)}.

\begin{proof}[Proof of Theorem \ref{Thm (i) implies (ii)}]
    As observed above, we may reduce to the case where $\mathcal{A}$ is commutative. Then $(\iota, \pi_{2, \mathcal{A}})$ is a normal covariant representation of the amenable $W^*$-dynamical system $(\mathcal{A}, \Gamma, \alpha)$. By \cite[Corollary 3.7]{BC22}, $\pi_{2, \mathcal{A}} \prec \lambda_{\Gamma}$. The conclusion now follows immediately from Theorem \ref{key of (i) implies (ii)}.    \end{proof}

We next investigate whether (ii) implies (i). Since this implication holds in the classical setting, any counterexample, if it exists, must be genuinely noncommutative. Indeed, condition (ii) does not imply condition (i) in general, and we present a counterexample later. We therefore seek additional assumptions under which (ii) implies (i). Our approach is to realize the noncommutative Radon--Nikodym factor of $\mathcal{A} \rtimes \Gamma$ as the crossed product of a suitable $W^*$-dynamical subsystem. A similar idea was recently introduced in \cite[Definition 2.5 and Proposition 2.7]{AJZ25} in the tracial state setting. Using Connes cocycle derivative, we extend this construction to the general case.

\begin{definition}\label{Gamma-RN-factor def}
    The $\Gamma$-Radon--Nikodym factor of $(\mathcal{A}, \zeta)$ is the von Neumann subalgebra $\mathcal{A}_{\textnormal{RN}} \subseteq \mathcal{A}$ generated by the Connes cocycle derivatives
    \begin{align*}
        \left\{\left(D \left(\zeta \circ \alpha_{\gamma} \right) : D \zeta \right)_{t} : \gamma \in \Gamma, t \in \mathbb{R} \right\}.
    \end{align*}
\end{definition}

If $\zeta$ is tracial, we have
\begin{align*}
    \left( D \left(\zeta \circ \alpha_{\gamma} \right) : D\zeta \right)_{t} = \biggl( \frac{d\left( \gamma^{-1} \zeta \right)}{d \zeta} \biggr)^{it},
\end{align*}
and hence the above definition is indeed a generalization of \cite[Definiton 2.5]{AJZ25}. Using the basic properties of Connes cocycle derivatives, we next show that $\Gamma$-Radon--Nikodym factor of $(\mathcal{A}, \zeta)$ induces a $W^*$-dynamical subsystem.

\begin{proposition}
    The $\Gamma$-Radon--Nikodym factor $\mathcal{A}_{\textnormal{RN}}$ of $(\mathcal{A}, \zeta)$ is a $\Gamma$-invariant von Neumann subalgebra of $\mathcal{A}$. Consequently, $(\mathcal{A}_{\textnormal{RN}}, \Gamma, \alpha)$ is a $W^{*}$-dynamical subsystem of $(\mathcal{A}, \Gamma, \alpha)$.
\end{proposition}

\begin{proof}
    It suffices to show that $\alpha_{s}\left( \left( D \left(\zeta \circ \alpha_{\gamma} \right) : D\zeta \right)_{t} \right) \in \mathcal{A}_{\textnormal{RN}}$ for every $s, \gamma \in \Gamma$ and $t \in \mathbb{R}$. By the chain rule for Connes cocycle derivatives (\cite[Theorem VIII.3.7]{Tak03}),
    \begin{align*}
        \alpha_s \left( \left( D \left(\zeta \circ \alpha_{\gamma} \right) : D\zeta \right)_{t} \right)&=\left( D \left(\zeta \circ \alpha_{\gamma} \circ \alpha_{s^{-1}} \right) : D\left( \zeta \circ \alpha_{s^{-1}} \right) \right)_{t} \\&=\left( D \left(\zeta \circ \alpha_{\gamma s^{-1}} \right) : D\zeta \right)_{t} \left( D \zeta : D \left(\zeta \circ \alpha_{s^{-1}} \right) \right)_{t} \\&=\left( D \left(\zeta \circ \alpha_{\gamma s^{-1}} \right) : D\zeta \right)_{t} \left( D \left(\zeta \circ \alpha_{s^{-1}} \right) : D\zeta \right)_{t}^{*},
    \end{align*}
    which belongs to $\mathcal{A}_{\textnormal{RN}}$ by definition. This completes the proof.
\end{proof}

\begin{proposition}
    $\bigl( \mathcal{A} \rtimes \Gamma, \tilde{\zeta} \bigr)_{\textnormal{RN}}= \Bigl( \mathcal{A}_{\textnormal{RN}} \rtimes \Gamma, \widetilde{\zeta \vert _{\mathcal{A}_\textnormal{RN}}} \Bigr)$.
    
    In particular, $\mathcal{A} \rtimes \Gamma$ is $\textnormal{RN}$-irreducible, that is, $\mathcal{A} \rtimes \Gamma=\left( \mathcal{A} \rtimes \Gamma \right)_{\textnormal{RN}}$,  if and only if $\mathcal{A}=\mathcal{A}_{\textnormal{RN}}$.
\end{proposition}

\begin{proof}
    By \cite[Theorem X.1.17]{Tak03},
    \begin{align*}
        \sigma_{t}^{\tilde{\zeta}} \left(1 \otimes \lambda_{\gamma} \right) = \left(1 \otimes \lambda_{\gamma} \right) \pi\left( \left( D \left(\zeta \circ \alpha_{\gamma} \right) : D\zeta \right)_{t} \right),
    \end{align*}
    for every $\gamma \in \Gamma$ and $t \in \mathbb{R}$. The conclusion therefore follows immediately from the definitions of $\left( \mathcal{A} \rtimes \Gamma \right)_{\textnormal{RN}}$ and $\mathcal{A}_{\textnormal{RN}}$.
\end{proof}

Observe that $\alpha:\Gamma \to \textnormal{Aut}(\mathcal{A})$ is $\zeta$-preserving if and only if $\mathcal{A}_{\textnormal{RN}}=\mathbb{C}$. Combining this observation with Proposition \ref{state preserving action equivalent condition}, we obtain the following additional equivalent conditions.

\begin{proposition}
        The following conditions are equivalent.
        
        \textnormal{(1)} The action $\alpha:\Gamma \to \textnormal{Aut}(\mathcal{A})$ is $\zeta$-preserving.

    \textnormal{(2)} $\tilde{\zeta}$ is a hypertrace.

    \textnormal{(3)} $h_{\varphi}(\mathcal{A} \rtimes \Gamma, \tilde{\zeta})=0$.

    \textnormal{(4)} $\left(\mathcal{A} \rtimes \Gamma \right)_{\textnormal{RN}}=\mathcal{A}_{\textnormal{RN}}\rtimes \Gamma =M$.

    \textnormal{(5)} $\mathcal{A}_{\textnormal{RN}}=\mathbb{C}$.
\end{proposition}

We next investigate the relationship between the amenability of $(\mathcal{A}, \Gamma, \alpha)$ and that of $(\mathcal{A}_{\textnormal{RN}}, \Gamma, \alpha)$.

\begin{proposition} \label{amenability relation between sub $W^*$-dynamical system}
    Consider the following conditions.

    \textnormal{(1)} $(\mathcal{A}, \Gamma, \alpha)$ is an amenable $W^*$-dynamical system.

    \textnormal{(2)} $(\mathcal{A}_\textnormal{RN}, \Gamma, \alpha)$ is an amenable $W^*$-dynamical system.

    Then \textnormal{(1)} $\implies$ \textnormal{(2)}. If we further assume that $Z(\mathcal{A}_{\textnormal{RN}}) \subseteq Z(\mathcal{A})$, then \textnormal{(1)} $\iff$ \textnormal{(2)}.
    
\end{proposition}

\begin{proof}
    Since $\mathcal{A}_\textnormal{RN} \rtimes \Gamma=\left(\mathcal{A} \rtimes \Gamma \right)_{\textnormal{RN}}$ is invariant under $\sigma_{t}^{\tilde{\zeta}}$, for every $t \in \mathbb{R}$, \cite[Theorem IX.4.2]{Tak03} yields a normal conditional expectation $E_{1} : \mathcal{A} \rtimes \Gamma \to \mathcal{A}_{\textnormal{RN}}\rtimes\Gamma$. Since $\mathcal{A}_{\textnormal{RN}} \rtimes \Gamma$ contains $1 \otimes L(\Gamma)$, $E_{1}$ is $\Gamma$-equivariant. Let $E_2 : \mathcal{A}_{\textnormal{RN}}\rtimes\Gamma \to \mathcal{A}_{\textnormal{RN}}$ be the canonical normal $\Gamma$-equivariant conditional expectation.

    Suppose (1) holds. Then there exists a $\Gamma$-equivariant norm-one projection $P_{1}: \ell^{\infty}(\Gamma) \bar {\otimes}\mathcal{A} \to \mathcal{A}$. Since each maps are $\Gamma$-equivariant, the composition
    \begin{align*}
        E_{2} \circ E_{1} \circ \iota_{1} \circ P_{1} \circ \iota_{2}:\ell^{\infty}(\Gamma) \bar {\otimes} \mathcal{A}_{\textnormal{RN}} \to \mathcal{A}_{\textnormal{RN}}
    \end{align*}
    is a $\Gamma$-equivariant norm-one projection from $\ell^{\infty}(\Gamma) \bar {\otimes} \mathcal{A}_{\textnormal{RN}}$ onto $\mathcal{A}_{\textnormal{RN}}$, where $\iota_{1}:\mathcal{A} \to \mathcal{A} \rtimes \Gamma$, $\iota_{2}:\ell^{\infty}(\Gamma) \bar {\otimes} \mathcal{A}_{\textnormal{RN}} \to \ell^{\infty}(\Gamma) \bar{\otimes} \mathcal{A}$ are the canonical inclusions. Hence (2) holds.
    
    The final assertion follows immediately from \cite[Corollaire 3.8]{Ana82} (see also \cite[Théorème 3.3]{Ana87}).
\end{proof}

The preceding proposition enables us to establish the implication (ii) $\implies$ (i) under a natural additional assumption $Z(\mathcal{A}_{\textnormal{RN}}) \subseteq Z(\mathcal{A})$.

\begin{theorem}\label{(ii) implies (i) case}     Suppose that $Z(\mathcal{A}_{\textnormal{RN}}) \subseteq Z(\mathcal{A})$. (In particular, this condition holds if $\mathcal{A}$ is commutative.)
    Then \textnormal{(ii)} $\implies$ \textnormal{(i)}. Equivalently, if
    \begin{align*}
        h_{\varphi}(\mathcal{A} \rtimes \Gamma, \tilde{\zeta})=h(\varphi),
    \end{align*}
    then $(\mathcal{A}, \Gamma, \alpha)$ is an amenable $W^*$-dynamical system.
\end{theorem}

\begin{proof}
    Since conditions \textnormal{(ii)} and \textnormal{(iv)} are equivalent,
    \begin{align*}
        \mathcal{B}_{\varphi} \cong (\mathcal{A} \rtimes \Gamma)_{\textnormal{RN}}=\mathcal{A}_{\textnormal{RN}}\rtimes \Gamma.
    \end{align*}
    By \cite[Proposition 2.4]{DP22}, $\mathcal{B}_{\varphi}$ is injective. Hence $\mathcal{A}_{\textnormal{RN}} \rtimes \Gamma$ is injective as well. It follows from \cite[Corollaire 4.2]{Ana79} that the $W^*$-dynamical system $(\mathcal{A}_{\textnormal{RN}}, \Gamma, \alpha)$ is amenable. Finally, since $Z(\mathcal{A}_{\textnormal{RN}}) \subseteq Z(\mathcal{A})$, Proposition \ref{amenability relation between sub $W^*$-dynamical system} implies that $(\mathcal{A}, \Gamma, \alpha)$ is amenable.
\end{proof}

When $\zeta$ is tracial, \cite[Proposition 2.6]{AJZ25} shows that $\mathcal{A}_{\textnormal{RN}} \subseteq Z(\mathcal{A})$. Therefore, the preceding theorem immediately yields the following corollary.

\begin{corollary}\label{tracial case (ii) implies (i)}
    Suppose that $\zeta$ is tracial. Then \textnormal{(ii)} $\implies$ \textnormal{(i)}. Equivalently, if
    \begin{align*}
        h_{\varphi}(\mathcal{A} \rtimes \Gamma, \tilde{\zeta})=h(\varphi),
    \end{align*}
    then $(\mathcal{A}, \Gamma, \alpha)$ is an amenable $W^*$-dynamical system.
\end{corollary}

Combining the preceding results, we obtain the following characterizations of amenable $W^{*}$-dynamical systems equipped with a tracial state for discrete groups with the rapid decay property. This extends \cite[Theorem 6.4]{ADSW24} to the noncommutative setting.

\begin{corollary}\label{tracial case RD group, characterization of amenable action}
   Suppose that $\Gamma$ has the rapid decay property with respect to a length function $\mathcal{L}$, and that $\mu$ has finite $\log(1+\mathcal{L})$-moment. Assume that $\zeta$ is tracial. Then the following conditions are equivalent.

    \textnormal{(1)} $(\mathcal{A}, \Gamma, \alpha)$ is an amenable $W^*$-dynamical system.

    \textnormal{(2)} $\pi_{2, \mathcal{A}} \prec \lambda_{\Gamma}$.

    \textnormal{(3)} $h_{\varphi}(\mathcal{A} \rtimes \Gamma, \tilde{\zeta})=h(\varphi)$.
\end{corollary}

\begin{proof}
    (1) $\implies$ (2) This is an immediate consequence of \cite[Corollary 3.7]{BC22}.

    (2) $\implies$ (3) This follows from Theorem \ref{key of (i) implies (ii)}.

    (3) $\implies$ (1) This follows from Corollary \ref{tracial case (ii) implies (i)}.\end{proof}

We next derive additional characterizations of conditions (ii), (iii), and (iv) in terms of the classical Poisson boundary and the $W^{*}$-dynamical system itself, rather than its crossed product. We begin by observing that the stationary state $\zeta_{\varphi}$ is the unique normal $\varphi$-stationary hyperstate on $\mathcal{B}_{\varphi}$.

\begin{lemma}\label{only normal stationary hyperstate on poisson boundary}
    The unique normal $\varphi$-stationary hyperstate on $\mathcal{B}_{\varphi}$ is the stationary state $\zeta_{\varphi}$.
\end{lemma}
\begin{proof}
    By \cite[Theorem 4.1]{DP22}, the identity map is the unique normal $M$-bimodular ucp map from $\mathcal{B}_{\varphi}$ into itself. Moreover, the bijection between the set of $M$-bimodular ucp maps on $\mathcal{B}_{\varphi}$ and the set of $\varphi$-staionary hyperstates on $\mathcal{B}_{\varphi}$ established in \cite[Theorem 3.2(1)]{Zho24a} restricts to a bijection between the set of normal $M$-bimodular ucp maps and the set of normal $\varphi$-stationary hyperstates. The conclusion follows immediately.
\end{proof}

\begin{proposition}
    The following conditions are equivalent.

    \textnormal{(ii)} $h_{\varphi}(\mathcal{A} \rtimes \Gamma, \tilde{\zeta})=h(\varphi)$.
    
    \textnormal{(iii)} There exists a state-preserving $M$-bimodular ucp map
    \begin{align*}
        \mathcal{P}:(\mathcal{B}_{\varphi}, \zeta_{\varphi}) \to (\mathcal{A} \rtimes \Gamma, \tilde{\zeta}).
    \end{align*}
    
    \textnormal{(iv)} There exists a state-preserving $M$-bimodular $*$-isomorphism
    \begin{align*}
        \mathcal{P}:(\mathcal{B}_{\varphi}, \zeta_{\varphi}) \to (\mathcal{A}_{\textnormal{RN}} \rtimes \Gamma, \widetilde{\zeta \vert _{\mathcal{A}_{\textnormal{RN}}}}).
    \end{align*} 
    
    \textnormal{(v)} There exists a state-preserving $\Gamma$-equivariant ucp map
    \begin{align*}
        \mathcal{P}_{0}:\left(L^{\infty}(B, \nu_{B}), \int_{B} \cdot \, d\nu_{B} \right) \to (\mathcal{A},\zeta),
    \end{align*}
    where $(B, \nu_{B})$ is the $\mu$-Poisson boundary of $\Gamma$.

    \textnormal{(vi)} There exists a state-preserving $\Gamma$-equivariant $*$-isomorphism
    \begin{align*}
        \mathcal{P}_{0}:\left(L^{\infty}(B, \nu_{B}), \int_{B} \cdot \, d\nu_{B} \right) \to \left(\mathcal{A}_{\textnormal{RN}}, \zeta \vert_{\mathcal{A}_{\textnormal{RN}}} \right).
    \end{align*}
\end{proposition}

\begin{proof}
    By Proposition \ref{(ii), (iii), (iv) are equivalent}, conditions \textnormal{(ii)}, \textnormal{(iii)}, and \textnormal{(iv)} are equivalent.

 \textnormal{(vi)} $\implies$ \textnormal{(v)} This is immediate.

    \textnormal{(v)} $\implies$ \textnormal{(iii)} By \cite[Theorem 4.1]{Izu04}, $L^{\infty}(B, \nu_{B}) \rtimes \Gamma \cong \mathcal{B}_{\varphi}$. Since $\nu_{B}$ is $\mu$-stationary, the dual weight $\widetilde{\int_{B} \cdot \, d\nu_{B}}$ is a normal $\varphi$-stationary hyperstate on $\mathcal{B}_{\varphi}$. By Lemma \ref{only normal stationary hyperstate on poisson boundary}, this hyperstate coincides with $\zeta_{\varphi}$. Hence, $\mathcal{P}_0$ induces the desired state-preserving $M$-bimodular ucp map $\mathcal{P}$, proving (iii).

    \textnormal{(iv)} $\implies$ \textnormal{(vi)} Suppose that there exists a state-preserving $M$-bimodular $*$-isomorphism
    \begin{align*}
        \mathcal{P}:(\mathcal{B}_{\varphi}, \zeta_{\varphi}) \to \left(\mathcal{A}_{\textnormal{RN}} \rtimes \Gamma, \widetilde{\zeta \vert _{\mathcal{A}_{\textnormal{RN}}}} \right).
    \end{align*}
    By \cite[Corollary VIII.1.4 and Theorem X.1.17(ii)]{Tak03},
    \begin{align*}
    \mathcal{P}\left( \tilde{\pi} \biggl( \Bigl( \frac{d(\gamma^{-1}\nu_{B})}{d\nu_{B}} \Bigr)^{it} \biggr) \right)=\pi\left( \left(D \left(\zeta \vert  _{\mathcal{A}_{\textnormal{RN}}} \circ \alpha_{\gamma}  \right) : D \zeta \vert _{\mathcal{A}_{\textnormal{RN}}} \right)_{t} \right),
    \end{align*}
    for every $\gamma \in \Gamma$ and $t \in \mathbb{R}$, where $\tilde{\pi}$ is defined in the same way as $\pi$ for the $W^*$-dynamical system $(L^{\infty}(B, \nu_{B}), \Gamma)$, where the action is the left translation action given by
    \begin{align*}
        (\lambda_{s}f)(r)=f(s^{-1}r), \quad f \in L^{\infty}(B, \nu_{B}), \, s, r \in \Gamma.
    \end{align*}
    Let $E : \mathcal{A}_{\textnormal{RN}} \rtimes \Gamma \to \mathcal{A}_{\textnormal{RN}}$ be the canonical $\Gamma$-equivariant conditional expectation. Then
    \begin{align*}
        \mathcal{P}_{0} :=E \circ \mathcal{P} \circ \iota : \Bigl(L^{\infty}(B, \nu_{B}), \int_{B} \cdot \, d\nu_{B} \Bigr) \to \left(\mathcal{A}_{\textnormal{RN}}, \zeta \vert_{\mathcal{A}_{\textnormal{RN}}} \right)
\end{align*}
is a state-preserving $\Gamma$-equivariant $*$-isomorphism satisfying
\begin{align*}
    \biggl( \frac{d(\gamma^{-1}\nu_{B})}{d\nu_{B}} \biggr)^{it} \mapsto \left(D \left(\zeta \vert  _{\mathcal{A}_{\textnormal{RN}}} \circ \alpha_{\gamma}  \right) : D \zeta \vert _{\mathcal{A}_{\textnormal{RN}}} \right)_{t}=\left(D \left( \left( \zeta  \circ \alpha_{\gamma} \right) \vert  _{\mathcal{A}_{\textnormal{RN}}}  \right) : D \zeta \vert _{\mathcal{A}_{\textnormal{RN}}} \right)_{t},
\end{align*}
for every $\gamma \in \Gamma$ and $t \in \mathbb{R}$, where $\iota:\left(L^{\infty}(B, \nu_{B}), \int_{B} \cdot \, d\nu_{B} \right) \to (\mathcal{B}_{\varphi}, \zeta_{\varphi})$ is the canonical state-preserving inclusion.
\end{proof}

In particular, if condition (ii) holds, then $\mathcal{A}_{\textnormal{RN}}$ is commutative, and hence $Z(\mathcal{A}_{\textnormal{RN}})=\mathcal{A}_{\textnormal{RN}}$. We now return to the question of whether (ii) implies (i) in general. Although this implication holds under the additional assumptions established above, it fails in general. We begin by introducing a genuinely noncommutative example that naturally fits into our framework.

\begin{example}\label{fundamental counterexample}
    Let $(X, \nu)$ be a $(\Gamma, \mu)$-stationary probability space.  Let $(\mathcal{A}, \Gamma, \alpha)$ be the $W^*$-dynamical system defined by
    \begin{align*}
        \mathcal{A}=L^{\infty}(X, \nu) \rtimes \Gamma, \qquad \alpha_{s}=\textnormal{Ad} \lambda_{s},
    \end{align*}
    and let
    \begin{align*}
        \zeta=\widetilde{\int_{X} \cdot \, d\nu}
    \end{align*}
    be the state on $\mathcal{A}$. Since $\nu$ is $\mu$-stationary, it is straightforward to verify that $\zeta$ is a normal faithful $\mu$-stationary state on $\mathcal{A}$. Moreover,
    \begin{align*}
        \widetilde{\int_{X} \cdot \, d\nu} \circ \alpha _{s} = \widetilde{\int_{X} \cdot \, d\nu \circ \lambda_{s}},
    \end{align*}
    for every $s \in \Gamma$. Hence, by \cite[Theorem X.1.17(iii)]{Tak03},
    \begin{align*}
    (D(\zeta \circ \alpha_{s}) : D\zeta)_{t}&=\biggl(D\Bigl(\widetilde{\int_{X} \cdot \, d\nu \circ \lambda_{s}} \Bigr):D\Bigl(\widetilde{\int_{X} \cdot \, d\nu} \Bigr) \biggr)_{t}\\&=\pi\biggl( \biggl(D\Bigl(\int_{X} \cdot \, d\nu \circ \lambda_{s} \Bigr):D\left(\int_{X} \cdot \, d\nu \right) \biggr)_{t} \, \biggr)\\&=\pi\biggl( \Bigl(\frac{d(s^{-1}\nu)}{d\nu} \Bigr)^{it}\biggr).
\end{align*}
Therefore, by the definition of the $\Gamma$-Radon--Nikodym factor $\mathcal{A}_{\textnormal{RN}}$,
\begin{align*}
    \mathcal{A}_{\textnormal{RN}}=\pi\left(L^{\infty}((X, \nu)_{\textnormal{RN}}) \right).
\end{align*}
Combining the above identification of the $\Gamma$-Radon--Nikodym factor with the Furstenberg entropy invariance of both the classical and noncommutative Radon--Nikodym factors (\cite[Lemma 1.13]{NZ00}, \cite[Theorem 3.6]{Zho24b}) and \cite[Example 5.3]{DP22}, we obtain
\begin{align*}
        h_{\varphi}(\mathcal{A} \rtimes \Gamma, \tilde{\zeta})&=h_{\varphi}\left( (\mathcal{A} \rtimes \Gamma, \tilde{\zeta})_{\textnormal{RN}} \right)\\&=h_{\varphi}\left(\mathcal{A}_{\textnormal{RN}} \rtimes \Gamma, \tilde{\zeta} \vert _{\mathcal{A}_{\textnormal{RN}} \rtimes \Gamma} \right)\\&=h_{\varphi}\left(\pi\left(L^{\infty}\left( \left(X, \nu \right)_{\textnormal{RN}} \right) \right) \rtimes \Gamma, \tilde{\zeta} \vert _{\mathcal{A}_{\textnormal{RN}} \rtimes \Gamma} \right)\\&=h_{\varphi}\left( L^{\infty}\left(\left(X, \nu \right)_{\textnormal{RN}} \right) \rtimes \Gamma, \zeta|_{L^{\infty}\left(\left(X, \nu \right)_{\textnormal{RN}} \right) \rtimes \Gamma} \right)\\&=h_{\mu}\left( \left(X, \nu \right)_{\textnormal{RN}} \right)\\&=h_{\mu}(X, \nu).
    \end{align*}
\end{example}

We now present an example showing that condition (ii) does not imply condition (i) in general.

\begin{example} \label{(ii) does not imply (i) in general}
    Let  $\Gamma$ be a countable ICC non-amenable group (for example, $\Gamma=\mathbb{F}_{2}$). Let $\mu$ be a nondegenerate probability measure on $\Gamma$, and let $(B, \nu_{B})$ be the $\mu$-Poisson boundary of $\Gamma$. Let $(\mathcal{A}, \Gamma, \alpha)$ be the $W^*$-dynamical system defined by
    \begin{align*}
        \mathcal{A}=L^{\infty}(B, \nu_{B}) \rtimes \Gamma, \qquad \alpha_{s}=\textnormal{Ad} \lambda_{s}.
    \end{align*}
    Let
    \begin{align*}
        \zeta=\widetilde{\int_{B} \cdot \, d\nu_{B}}
    \end{align*}
    be the state on $\mathcal{A}$. As observed in the previous example, $\zeta$ is a normal faithful $\mu$-stationary state on $\mathcal{A}$. Since $M=L(\Gamma)$ is a factor, \cite[Proposition 2.7]{DP22} implies that $\mathcal{A} \cong \mathcal{B}_{\varphi}$ is also a factor. Since $\mathcal{A}$ is a factor and $\Gamma$ is non-amenable, \cite[Corollaire 3.7]{Ana82} implies that $(\mathcal{A}, \Gamma, \alpha)$ is not an amenable $W^*$-dynamical system. On the other hands, by Example \ref{fundamental counterexample},
    \begin{align*}
        h_{\varphi}(\mathcal{A} \rtimes \Gamma, \tilde{\zeta)}=h_{\mu}(B, \nu_{B})=h(\Gamma, \mu)=h(\varphi).
    \end{align*}
    Hence, this example shows that condition (ii) does not imply condition (i) in general.
\end{example}

We also show that, in general, conditions (i) and (ii) do not imply $Z(\mathcal{A}_{\textnormal{RN}}) \subseteq Z(\mathcal{A})$.

\begin{example}
    Let $\Gamma$ be a countable amenable group that is not Choquet--Deny (for example, $\Gamma=\mathbb{Z} \times S_{\infty}$, where $S_{\infty}$ denotes the group of finite permutations of $\mathbb{N}$). Then there exists a nondegenerate probability measure $\mu$ on $\Gamma$ with $H(\Gamma, \mu)<\infty$ such that the $\mu$-Poisson boundary $(B, \nu_{B})$ of $\Gamma$ is nontrivial. Let $(\mathcal{A}, \Gamma, \alpha)$ be the $W^*$-dynamical system defined by
    \begin{align*}
        \mathcal{A}=L^{\infty}(B, \nu_{B}) \rtimes \Gamma, \qquad \alpha_{s}=\textnormal{Ad} \lambda_{s}.
    \end{align*}
    Let
    \begin{align*}
        \zeta=\widetilde{\int_{B} \cdot \, d\nu_{B}}
    \end{align*}
    be the state on $\mathcal{A}$. As observed in Example \ref{fundamental counterexample}, $\zeta$ is a normal faithful $\mu$-stationary state on $\mathcal{A}$. Since $\Gamma$ is amenable, $(\mathcal{A}, \Gamma, \alpha)$ is an amenable $W^*$-dynamical system. Moreover, by Example \ref{fundamental counterexample}, \begin{align*}
        h_{\varphi}(\mathcal{A} \rtimes \Gamma, \tilde{\zeta)}=h_{\mu}(B, \nu_{B})=h(\Gamma, \mu)=h(\varphi).
    \end{align*} Consequently, both conditions (i) and (ii) are satisfied.

    We now show that $Z(\mathcal{A}_{\textnormal{RN}}) \not\subseteq Z(\mathcal{A})$. By Example \ref{fundamental counterexample}, $\mathcal{A}_{\textnormal{RN}}=\pi\left(L^{\infty}(B, \nu_{B}) \right)$. Suppose, to the contrary, that $Z(\mathcal{A}_{\textnormal{RN}})=\pi\left(L^{\infty}(B, \nu_{B}) \right) \subseteq Z(\mathcal{A})$. Recall that the action $\Gamma \curvearrowright (B, \nu_{B})$ is ergodic (see, for example, \cite[Corollary 3.19]{Hou22}). Then, for every $s \in \Gamma$ and $f \in L^{\infty}(B, \nu_{B})$,
    \begin{align*}
    \lambda_{s} \pi(f)=\pi(s.f)\lambda_{s}=\lambda_{s}\pi(s.f),
    \end{align*}
    where the last equality follows from the assumption $\pi\left(L^{\infty}(B, \nu_{B}) \right) \subseteq Z(\mathcal{A})$. Therefore,
    \begin{align*}
        \pi(f)=\pi(s.f),
    \end{align*}
    and hence
    \begin{align*}
        f=s.f,
    \end{align*}
    for every $s \in \Gamma$ and $f \in L^{\infty}(B, \nu_{B})$. Since the action $\Gamma \curvearrowright (B, \nu_{B})$ is ergodic, it follows that $L^{\infty}(B, \nu_{B})=\mathbb{C}$. Thus, the $\mu$-Poisson boundary $(B, \nu_{B})$ is trivial, contradicting our choice of $\mu$. Therefore, $Z(\mathcal{A}_{\textnormal{RN}}) \not\subseteq Z(\mathcal{A})$. Hence, this example shows that conditions (i) and (ii) do not imply $Z(\mathcal{A}_{\textnormal{RN}}) \subseteq Z(\mathcal{A})$ in general.
\end{example}

We now consider the case where the Poisson boundary is unique stationary. Under this additional assumption, we obtain a stronger characterization. Following \cite[Definition 4.4]{Zho24c}, we say that the $\varphi$-Poisson boundary $\mathcal{B}_{\varphi}$ is $\varphi$-unique stationary if it admits a weakly dense $C^{*}$-subalgebra $\mathcal{B}_{0} \subseteq \mathcal{B}_{\varphi}$ containing $M$ such that $\zeta_{\varphi} \vert _{\mathcal{B}_{0}}$ is the unique $\varphi$-stationary hyperstate on $\mathcal{B}_{0}$. \cite[Example 4.6]{Zho24c} shows that if the classical $\mu$-Poisson boundary $(B, \nu_{B})$ of $\Gamma$ is a $\mu$-unique sationary boundary, then the $\varphi$-Poisson boundary $\mathcal{B}_{\varphi}$ is also $\varphi$-unique stationary. In this case, one may take
\begin{align*}
    \mathcal{B}_{0}=C(\bar{B}) \rtimes_{r} \Gamma,
\end{align*}
where $(\bar{B}, \bar{\nu})$ is a compact metrizable model of $(B, \nu_{B})$. The following corollary is an immediate consequence of \cite[Corollary 4.9]{Zho25}.

\begin{corollary}
    Suppose that the $\mu$-Poisson boundary $(B, \nu_{B})$ of $\Gamma$ is $\mu$-unique stationary. If $\mathcal{A} \rtimes \Gamma$ is injective, then
    \begin{align*}
        h_{\varphi}(\mathcal{A} \rtimes \Gamma, \tilde{\zeta})=h(\varphi).
    \end{align*}
\end{corollary}
\begin{proof}
    By \cite[Example 4.6]{Zho24c}, the $\varphi$-Poisson boundary $\mathcal{B}_{\varphi}$ is $\varphi$-unique stationary. Since $\left(\mathcal{B}_{\varphi}, \zeta_{\varphi} \right)$ is $\varphi$-unique stationary and $\mathcal{A} \rtimes \Gamma$ is injective, \cite[Corollary 4.9]{Zho25} yields
    \begin{align*}
        h(\varphi)=h_{\varphi}(\mathcal{B}_{\varphi}, \zeta_{\varphi}) \leq h_{\varphi}(\mathcal{A} \rtimes \Gamma, \tilde{\zeta}) \leq h(\varphi).
    \end{align*}
    Hence,
    \begin{align*}
        h_{\varphi}(\mathcal{A} \rtimes \Gamma, \tilde{\zeta})=h(\varphi).
    \end{align*}
\end{proof}

Recall that, by \cite[Corollaire 4.2]{Ana79}, the crossed product $\mathcal{A} \rtimes \Gamma$ is injective if and only if $\mathcal{A}$ is injective and $(\mathcal{A}, \Gamma, \alpha)$ is an amenable $W^*$-dynamical system. Therefore, the preceding corollary shows that, if the $\mu$-Poisson boundary $(B, \nu_{B})$ of $\Gamma$ is $\mu$-unique stationary and $\mathcal{A}$ is injective, then amenability of $(\mathcal{A}, \Gamma, \alpha)$ implies the maximality of the Furstenberg entropy of the crossed product, that is,
\begin{align*}
    h_{\varphi}(\mathcal{A} \rtimes \Gamma, \tilde{\zeta})=h(\varphi).
\end{align*}

Combining the above observations with Corollary \ref{tracial case (ii) implies (i)}, we obtain the following characterization of amenable $W^{*}$-dynamical systems.

\begin{corollary}
    Suppose that the $\mu$-Poisson boundary $(B, \nu_{B})$ of $\Gamma$ is $\mu$-unique stationary, that $\mathcal{A}$ is injective, and that $\zeta$ is tracial. Then the following conditions are equivalent.

    \textnormal{(i)} $(\mathcal{A}, \Gamma, \alpha)$ is an amenable $W^{*}$-dynamical system.

    \textnormal{(ii)} $h_{\varphi}(\mathcal{A} \rtimes \Gamma, \tilde{\zeta})=h(\varphi)$.
\end{corollary}

Furthermore, \cite[Corollary 4.13]{Zho25} characterizes the RN-irreducible $\varphi$-stationary $W^*$-extensions of $(M, \tau)$ under the assumption that the $\varphi$-Poisson boundary is $\varphi$-unique stationary. The following characterizations are immediate consequences of this result together with \cite[Corollaire 4.2]{Ana79}.

\begin{corollary}
       Suppose that the $\mu$-Poisson boundary $(B, \nu_{B})$ of $\Gamma$ is $\mu$-unique stationary, and that $(\mathcal{A} \rtimes \Gamma, \tilde{\zeta})$ is RN-irreducible. Then the following conditions are equivalent.
      
      \textnormal{(1)} $h_{\varphi}(\mathcal{A} \rtimes \Gamma, \tilde{\zeta})=h(\varphi)$.
      
      \textnormal{(2)} There exists a state-preserving $M$-bimodular $*$-isomorphism
      \begin{align*}
          \mathcal{P}:(\mathcal{B}_{\varphi}, \zeta_{\varphi}) \to (\mathcal{A} \rtimes \Gamma, \tilde{\zeta}).
      \end{align*}
      
      \textnormal{(3)} $\mathcal{A} \rtimes \Gamma$ is injective.
      
      \textnormal{(4)} $\mathcal{A}$ is injective and $(\mathcal{A}, \Gamma, \alpha)$ is an amenable $W^*$-dynamical system.
\end{corollary}

\begin{proof}
    By \cite[Example 4.6]{Zho24c}, the $\varphi$-Poisson boundary $\mathcal{B}_{\varphi}$ is $\varphi$-unique stationary. The equivalence of (1), (2), and (3) is an immediate consequence of \cite[Corollary 4.13]{Zho25}. The equivalence of (3) and (4) follows from \cite[Corollaire 4.2]{Ana79}.
\end{proof}

\end{document}